\documentclass[pdflatex,sn-mathphys-num]{sn-jnl}

\usepackage{amsmath,amssymb,amsthm}
\usepackage{xcolor}
\theoremstyle{thmstyleone}
\newtheorem{theorem}{Theorem}
\newtheorem{corollary}[theorem]{Corollary}
\newtheorem{lemma}[theorem]{Lemma}

\newcommand{\R}{\mathbb R}
\newcommand{\C}{\mathbb C}
\newcommand{\F}{\mathbb F}
\newcommand{\E}{\mathbb E}
\newcommand{\pt}{\widehat{\otimes}_{\pi}}
\newcommand{\tr}{\operatorname{tr}}
\newcommand{\op}{\mathrm{op}}
\newcommand{\T}{^{\mathsf T}}
\newcommand{\signs}{\{-1,1\}}
\newcommand{\ip}[2]{\langle #1,#2\rangle}
\begin{document}

\title[Cotype of triple projective tensor products]{Cotype of Triple Projective Tensor Products of Hilbert Spaces}

\author[1]{\fnm{Zhiyao} \sur{Fang}}
\email{fzy73@stu.aqnu.edu.cn}

\author[1]{\fnm{Ying} \sur{Xu}}
\email{\textcolor{black}{Y26220046@stu.aqnu.edu.cn}}

\author*[1]{\fnm{Qi} \sur{Liu}}
\email{liuq67@aqnu.edu.cn}

\author[2]{\fnm{Yongjin} \sur{Li}}
\email{\textcolor{black}{stslyj@mail.sysu.edu.cn}}

\affil[1]{%
    \orgdiv{School of Mathematics and Statistics},
    \orgname{Anqing Normal University},
    \orgaddress{%
        \city{Anqing},
        \postcode{246133},
        \state{Anhui},
        \country{China}
    }
}

\affil[2]{%
    \orgdiv{Department of Mathematics},
    \orgname{Sun Yat-sen University},
    \orgaddress{%
        \city{Guangzhou},
        \postcode{510275},
        \state{Guangdong},
        \country{China}
    }
}

\abstract{We answer a question of Gilles Pisier (\emph{Random Series of Trace Class Operators}, 2011, arXiv:1103.2090, Final Remarks~(iii)) by proving that \(\ell_2\pt\ell_2\pt\ell_2\) has no finite cotype.}

\keywords{Projective tensor product, Rademacher cotype, Hilbert space, Hadamard matrix}
\pacs[MSC Classification]{46B28, 46B07}
\maketitle

\clearpage
\section{Introduction}\label{sec:introduction}

\begin{samepage}
In \emph{Random Series of Trace Class Operators} (2011, p.~11, Final Remarks~(iii)), Gilles Pisier posed the following open problem for \(E=F=G=\ell_2\) \cite{Pisier2011}.
\begin{quote}
\emph{Does the completed projective tensor product
\(\ell_2\pt\ell_2\pt\ell_2\) have Rademacher cotype \(q\) for some \(2\le q<\infty\)?}
\end{quote}
\par
\end{samepage}

The projective tensor product of two Hilbert spaces is isometric to a trace-class space. In particular, \(\ell_2\pt\ell_2\) has cotype \(2\) by the work of Tomczak-Jaegermann \cite{TJ1974}. Bri\"et, Naor and Regev \cite[Theorem~1.1]{BNR2012} proved that \(\ell_{p_1}\pt\ell_{p_2}\pt\ell_{p_3}\) has no finite cotype when \(1<p_1,p_2,p_3<\infty\) and \(\sum_{i=1}^3 p_i^{-1}\le1\). For three Hilbert factors the sum is \(3/2\).

Giladi, Prochno, Sch\"utt, Tomczak-Jaegermann and Werner \cite[Theorem~A]{GPSTW2017} showed that the volume ratio of \((\ell_2^N)^{\otimes_\pi 3}\) is bounded independently of \(N\). The Bourgain--Milman inequality they recall bounds the volume ratio from above in terms of the cotype-\(2\) constant. This direction gives no upper bound on the cotype constant from the volume-ratio bound. Their Corollary~7.1 rules out cotype \(\alpha\) for specified exponent triples and ranges of \(\alpha\). With \(p_1\le p_2\le p_3\), every case in that corollary requires either \(p_2^{-1}+p_3^{-1}<1/2\) or \(\sum_{i=1}^3 p_i^{-1}\le1\). For \(p_1=p_2=p_3=2\), the respective sums are \(1\) and \(3/2\). In Section~3.4 of \cite{GPSTW2017}, the authors explicitly leave open whether the triple projective tensor product of Hilbert spaces has finite cotype.

For \(\F\in\{\R,\C\}\), write \(\ell_p^d(\F)\) for the \(d\)-dimensional sequence space over \(\F\). We use \(\otimes_\pi\) for the algebraic tensor product with the projective norm and \(\pt\) for its completion. On a triple algebraic tensor product, the projective norm of \(z\) is the infimum of \(\sum_j\|u_j\|\|v_j\|\|w_j\|\) over the representations \(z=\sum_j u_j\otimes v_j\otimes w_j\). For a Banach space \(X\) and \(2\le q<\infty\), let \(C_q(X)\) be the least constant in
\[
 \left(\sum_{i=1}^m \|z_i\|^q\right)^{1/q}
 \le C_q(X)\,\E_{\varepsilon}
       \left\|\sum_{i=1}^m \varepsilon_i z_i\right\|
 \qquad(z_1,\ldots,z_m\in X),
\]
Here \(\E_{\varepsilon}\) denotes expectation over \(\varepsilon=(\varepsilon_1,\ldots,\varepsilon_m)\), a vector of independent symmetric signs. We set \(C_q(X)=\infty\) if no finite constant works. The space has finite cotype if \(C_q(X)<\infty\) for some finite \(q\).

\begin{theorem}\label{thm:cube}
Let \(n\ge2\) be a power of two and put \(D=2^n\). The real space
\[
 X_{n,\R}=\ell_2^n(\R)\otimes_\pi
                 \ell_2^D(\R)\otimes_\pi\ell_2^D(\R)
\]
contains a \(1\)-complemented isometric copy of \(\ell_\infty^n(\R)\).
\end{theorem}

\begin{corollary}\label{cor:cotype}
For \(N\ge4\) and \(2\le q<\infty\), writing
\(Y_{N,\F}=(\ell_2^N(\F))^{\otimes_\pi 3}\), one has
\[
 C_q(Y_{N,\R})\ge \left(\tfrac12\log_2 N\right)^{1/q},
 \qquad
 C_q(Y_{N,\C})\ge \tfrac1{\sqrt2}\left(\tfrac12\log_2 N\right)^{1/q}.
\]
Consequently, over either scalar field the completed projective tensor product of any three infinite-dimensional Hilbert spaces has no finite cotype.
\end{corollary}

The construction represents each vertex of the real cube as an average of elementary tensors of projective norm one. The same matrices define coordinate functionals of norm at most one, which give the opposite estimates and the projection onto the copy of \(\ell_\infty^n\).

\section{Technical Lemmas}\label{sec:technical-lemmas}

Fix \(n\) and \(D\) as in Theorem~\ref{thm:cube}. On the Hilbert tensor product \((\R^2)^{\otimes_2 n}\), let \(I=I_2\) and set
\[
 Z=\begin{pmatrix}1&0\\0&-1\end{pmatrix},
 \qquad W=\begin{pmatrix}0&1\\1&0\end{pmatrix}.
\]
The matrices \(Z\) and \(W\) are symmetric involutions and \(ZW=-WZ\). For \(1\le j\le n\), define
\[
\begin{aligned}
 G_j &= Z^{\otimes(j-1)}\otimes W\otimes I^{\otimes(n-j)},\\
 K_j &= I^{\otimes(j-1)}\otimes W\otimes Z^{\otimes(n-j)} .
\end{aligned}
\]
A tensor power with exponent zero stands for the scalar \(1\). For \(j<k\), exchanging \(G_j\) and \(G_k\) introduces a minus sign at position \(j\), and exchanging \(K_j\) and \(K_k\) introduces a minus sign at position \(k\). If \(j>k\), exchanging \(G_j\) and \(K_k\) introduces one minus sign at position \(k\) and one at position \(j\), so the signs cancel. If \(j\le k\), the two matrices commute at every tensor position. Thus
\begin{equation}\label{eq:clifford}
 \begin{gathered}
 G_jG_k+G_kG_j=2\delta_{jk}I_D,\qquad
 K_jK_k+K_kK_j=2\delta_{jk}I_D,\\
 G_jK_k=K_kG_j .
 \end{gathered}
\end{equation}
For \(u\in\R^n\), put \(\Gamma(u)=\sum_{j=1}^n u_jG_j\). By \eqref{eq:clifford},
\[
 \Gamma(u)\Gamma(v)+\Gamma(v)\Gamma(u)=2\ip{u}{v}I_D,
 \qquad \Gamma(u)^2=\|u\|_2^2 I_D .
\]

Let \(H_n=(h_{ji})\) be the Sylvester Hadamard matrix of order \(n\). Starting with \(H_1=(1)\), its recursion is
\[
 H_{2k}=\begin{pmatrix}H_k&H_k\\ H_k&-H_k\end{pmatrix}.
\]
All its entries are signs, and \(H_n\T H_n=nI_n\) follows by induction. Write \(h_i\) for its \(i\)-th column and \(h_i\odot a\) for its coordinatewise product with \(a\). Define the matrix-valued linear map
\[
 A_i(a)=\Gamma(h_i\odot a)K_i,\qquad a\in\R^n .
\]
The factors on the right are symmetric and commute, so \(A_i(a)\) is symmetric. Moreover \(A_i(a)^2=\|a\|_2^2 I_D\), and hence
\begin{equation}\label{eq:pencil-norm}
 \|A_i(a)\|_{\op}=\|a\|_2 .
\end{equation}
Here \(\|\cdot\|_{\op}\) denotes the operator norm on the Euclidean space of dimension \(D\) over the relevant scalar field.

Let \(\mathcal A=n^{-1/2}\signs^n\), and write \(\E_a\) for the average over \(a\) drawn uniformly from \(\mathcal A\). For every \(a\in\mathcal A\),
\[
 \ip{h_i\odot a}{h_l\odot a}
 =\sum_{r=1}^n h_{ri}h_{rl}a_r^2
 =\frac1n\sum_{r=1}^n h_{ri}h_{rl}
 =\delta_{il}.
\]
The matrices \(\Gamma(h_i\odot a)\) and \(\Gamma(h_l\odot a)\) therefore anticommute for \(i\ne l\), as do \(K_i\) and \(K_l\). Combining the two sign changes shows that \(A_i(a)\) and \(A_l(a)\) commute.

\begin{lemma}\label{lem:rank-one}
For \(s\in\signs^n\) and \(a\in\mathcal A\), the matrix
\[
 P_s(a)=2^{-n}\prod_{i=1}^n\big(I_D+s_iA_i(a)\big)
\]
is a rank-one orthogonal projection.
\end{lemma}

\begin{proof}
The matrices \((I_D+s_iA_i(a))/2\) are commuting orthogonal projections. Their product is an orthogonal projection. For \(S\subseteq\{1,\ldots,n\}\), denote by \(A_S(a)\) the product of the \(A_i(a)\) with \(i\in S\), in increasing order, and set \(A_\varnothing(a)=I_D\). By \eqref{eq:clifford}, conjugation by \(K_l\) fixes \(A_l(a)\) and negates \(A_i(a)\) when \(i\ne l\). Therefore
\[
 K_l A_S(a)K_l
 =(-1)^{|S|-\mathbf{1}_{\{l\in S\}}}A_S(a).
\]
For nonempty \(S\) of even cardinality choose \(l\in S\). For \(S\) of odd cardinality choose \(l\notin S\), which is possible because \(n\) is even. In each case \(K_lA_S(a)K_l=-A_S(a)\), so \(\tr A_S(a)=0\). The empty product contributes the entire trace of \(P_s(a)\), which is \(2^{-n}\tr I_D=1\).
\end{proof}

\begin{lemma}\label{lem:higher-moments}
If \(|S|\ge2\), then \(\E_a\,a\otimes A_S(a)=0\).
\end{lemma}

\begin{proof}
Write \(S=\{i_1<\cdots<i_k\}\) and \(u_b=h_{i_b}\odot a\). Since the \(u_b\) are orthonormal, the matrices \(\Gamma(u_b)\) anticommute in pairs. The product \(\prod_{b=1}^k\Gamma(u_b)\) therefore equals its antisymmetrization. Expanding the latter gives
\begin{equation}\label{eq:alternating-expansion}
 \begin{aligned}
 \prod_{b=1}^k\Gamma(u_b)
 &=\frac1{k!}\sum_{\sigma\in\mathfrak S_k}
       \operatorname{sgn}(\sigma)
       \prod_{b=1}^k\Gamma(u_{\sigma(b)})\\
 &=\frac1{k!}\sum_{j_1,\ldots,j_k=1}^n
       \det(h_{j_l i_b})_{l,b=1}^k
       \left(\prod_{l=1}^k a_{j_l}\right)
       G_{j_1}\cdots G_{j_k}.
 \end{aligned}
\end{equation}
In \eqref{eq:alternating-expansion}, the determinant vanishes whenever two indices \(j_l\) coincide. In each remaining term, the coordinates \(a_{j_1},\ldots,a_{j_k}\) are distinct. Multiplying by any coordinate \(a_j\) leaves at least one sign appearing to an odd power, since \(k\ge2\). By independence and symmetry of the signs, \(\E_a\,a_j\prod_{l=1}^k a_{j_l}=0\). Finally, \(A_S(a)=\big(\prod_{b=1}^k\Gamma(u_b)\big)K_{i_1}\cdots K_{i_k}\) by \eqref{eq:clifford}, so the same vanishing holds for every coordinate of \(\E_a\,a\otimes A_S(a)\).
\end{proof}

\section{Proofs of the Main Results}\label{sec:main-proofs}

Write \(S_1^D(\F)\) for the space of \(D\times D\) matrices over \(\F\) with the trace norm \(\|B\|_1\), the sum of the singular values of \(B\). The linear map \(u\otimes v\mapsto uv\T\), with the ordinary transpose over either field, identifies \(\ell_2^D(\F)\otimes_\pi\ell_2^D(\F)\) isometrically with \(S_1^D(\F)\). Indeed, \(\|uv\T\|_1=\|u\|_2\|v\|_2\) gives one inequality, and a singular value decomposition gives the other, with conjugation absorbed into the second factor in the complex case. By associativity of the projective norm we use the identification \(X_{n,\F}=\ell_2^n(\F)\otimes_\pi S_1^D(\F)\). The projective norm on the latter space is the infimum of \(\sum_j\|a_j\|_2\|B_j\|_1\) over the representations \(\sum_j a_j\otimes B_j\).

\begin{proof}[Proof of Theorem~\ref{thm:cube}]
For \(1\le j\le n\), let \(e_j\) be the \(j\)-th coordinate vector of \(\ell_2^n(\R)\). Define the tensors \(x_1,\ldots,x_n\) by
\begin{equation}\label{eq:cube-vectors}
 x_i=\frac1{nD}\sum_{j=1}^n h_{ji} e_j\otimes G_jK_i
 \quad(1\le i\le n).
\end{equation}
Writing \(s_S=\prod_{i\in S}s_i\) with \(s_\varnothing=1\), we have \(P_s(a)=D^{-1}\sum_S s_S A_S(a)\). Its constant term makes no contribution to \(\E_a\,a\otimes P_s(a)\) since \(\E_a a=0\). The terms of degree at least two vanish by Lemma~\ref{lem:higher-moments}, and \(\E_a a_j a_k=\delta_{jk}/n\) gives the singleton terms. Thus for every \(s\in\signs^n\),
\begin{equation}\label{eq:vertex-representation}
 \E_a\,a\otimes P_s(a)=D^{-1}\sum_{i=1}^n s_i\,\E_a\,a\otimes A_i(a)
                    =\sum_{i=1}^n s_i x_i.
\end{equation}
Lemma~\ref{lem:rank-one} gives \(\|P_s(a)\|_1=1\) and \(\|a\|_2=1\) on \(\mathcal A\). Hence every sum in \eqref{eq:vertex-representation} has projective norm at most one. Since the unit ball of \(\ell_\infty^n(\R)\) is the convex hull of \(\signs^n\), it follows that \(\|\sum_i c_i x_i\|_\pi\le\|c\|_\infty\) for real \(c=(c_i)_{i=1}^n\).

Define a linear functional on \(X_{n,\R}\) by its values on simple tensors,
\[
 f_i(a\otimes B)=\tr\big(A_i(a)\T B\big).
\]
The trace pairing and \eqref{eq:pencil-norm} imply \(|f_i(a\otimes B)|\le \|a\|_2\|B\|_1\). The projective norm therefore gives \(\|f_i\|\le1\). From \(G_j\T G_j=I_D\), we obtain
\[
 f_i(x_l)
 =\frac{\tr(K_i\T K_l)}{nD}\sum_{j=1}^n h_{ji}h_{jl}
 =\delta_{il},
\]
using the orthogonality of the Hadamard columns and \(\tr(K_i\T K_i)=D\). In particular, \(\|\sum_l c_l x_l\|_\pi\ge |c_i|\) for every \(i\), which proves equality with \(\|c\|_\infty\). The map \(x\mapsto\sum_i f_i(x)x_i\) is a projection onto the span of the \(x_i\). Its norm is at most one by the isometry and exactly one because it is the identity on that span.
\end{proof}

\begin{proof}[Proof of Corollary~\ref{cor:cotype}]
We first use the same real tensors \eqref{eq:cube-vectors} in the complex projective product
\[
 X_{n,\C}=\ell_2^n(\C)\otimes_\pi S_1^D(\C).
\]
The finite identity \eqref{eq:vertex-representation} still holds, and each \(P_s(a)\) has complex trace norm one. Thus \(\|\sum_i s_i x_i\|_{\pi,\C}\le1\) for real signs \(s_i\). Extend \(A_i\) complex linearly. If \(z=u+\mathrm i v\), with \(u,v\in\R^n\), then \eqref{eq:pencil-norm} gives
\[
 \|A_i(z)\|_{\op}\le\|u\|_2+\|v\|_2\le\sqrt2\,\|z\|_2.
\]
The operator norm of an ordinary transpose equals that of the original matrix over \(\C\), since transposition preserves singular values. Consequently \(\tr(A_i(z)\T B)\) defines a complex linear functional on \(X_{n,\C}\) of norm at most \(\sqrt2\). It still takes the value \(1\) at \(x_i\). In particular,
\[
 \|x_i\|_{\pi,\C}\ge 1/\sqrt2
 \qquad(1\le i\le n).
\]

For \(N\ge4\), let \(n\) be the largest power of two at most \(\log_2 N\). Then \(n\ge2\), \(n\ge\frac12\log_2 N\), and \(D=2^n\le N\). The coordinate inclusions of the three factors of \(X_{n,\F}\) into \(\ell_2^N(\F)\) admit contractive left inverses. The tensor products of the inclusions and left inverses are contractions by the defining infimum of the projective norm. Their composition in the order left inverse after inclusion is the identity. Thus \(X_{n,\F}\) isometrically embeds in \(Y_{N,\F}\).

In the real case the tensors \(x_1,\ldots,x_n\) have norm one and every sign sum has norm one. In the complex case their norms are at least \(1/\sqrt2\) and every sign sum has norm at most one. The defining cotype inequality gives \(C_q(Y_{N,\R})\ge n^{1/q}\) and \(C_q(Y_{N,\C})\ge n^{1/q}/\sqrt2\), proving both estimates.

In each infinite-dimensional Hilbert space \(H_j\) over \(\F\), \(1\le j\le3\), choose an \(N\)-dimensional subspace \(E_j\) with inclusion \(J_j:E_j\to H_j\) and orthogonal projection \(Q_j:H_j\to E_j\). The tensor maps \(J=\bigotimes_{j=1}^3J_j\) and \(Q=\bigotimes_{j=1}^3Q_j\) are contractions for the projective norm, and \(QJ=I\) on the algebraic product of the \(E_j\). Their continuous extensions to the completions are still contractions and satisfy \(\widehat Q\widehat J=I\) by density. It follows that
\[
 \|u\|_\pi=\|\widehat Q\widehat J u\|_\pi
 \le \|\widehat J u\|_\pi\le \|u\|_\pi
 \qquad (u\in E_1\pt E_2\pt E_3).
\]
Hence \(Y_{N,\F}\) embeds isometrically in \(H_1\pt H_2\pt H_3\) for every \(N\). The bounds on \(C_q(Y_{N,\F})\) tend to infinity for each fixed finite \(q\).
\end{proof}

\backmatter

\begin{samepage}
\section*{Acknowledgements}
Thanks to all the members of the Functional Analysis Research team of the College of Mathematics and Statistics of Anqing Normal University for their discussion and correction of the difficulties and errors encountered in this paper.

\end{samepage}

\section*{Declarations}

\subsection*{Competing Interests}
The authors declare that there are no competing interests.

\subsection*{Funding Information}
Not applicable.

\subsection*{Data Availability Statement}
Not applicable.

\end{document}